\documentclass[11pt]{article}
\usepackage[utf8]{inputenc}
\usepackage[T1]{fontenc}
\usepackage{amsmath,amssymb,amsthm}
\usepackage[a4paper,margin=2.5cm]{geometry}
\usepackage{hyperref}

\newtheorem{theorem}{Theorem}
\newtheorem{lemma}[theorem]{Lemma}
\newtheorem{corollary}[theorem]{Corollary}
\newtheorem{proposition}[theorem]{Proposition}
\theoremstyle{remark}
\newtheorem{remark}[theorem]{Remark}

\newcommand{\R}{\mathbb{R}}
\newcommand{\Sgn}{\operatorname{Sgn}}
\newcommand{\sgn}{\operatorname{sgn}}
\newcommand{\Lp}[1]{|#1|_p}

\title{A sharp lower bound for the stopping time\\of the string with dry friction}
\author{Alain Haraux\\[4pt]
\small Sorbonne Universit\'e, Universit\'e Paris Cit\'e, CNRS,\\
\small Laboratoire Jacques-Louis Lions, LJLL, F-75005 Paris, France\\
\small \texttt{alain.haraux@sorbonne-universite.fr}}

\date{\today}

\begin{document}
\maketitle

\begin{abstract}
We consider the one-dimensional wave equation with dry (Coulomb) friction, $u_{tt}-u_{xx}+\Sgn(u_t)\ni 0$, with Dirichlet boundary conditions on $(0, L)$. Whether every finite-energy solution stops in finite time has been open since 1978. We show that stopping in finite time implies the stronger condition that both initial slope and  initial velocity are bounded. Moreover, when it is the case, the stopping time T is at least equal to $ \max \{ ||u_x(0, .)||_{\infty}, ||u_t(0, .)||_{\infty} \}- \frac{L}{2}$. This result is in general sharp. 
\end{abstract}

\bigskip

\qquad {\small \bf AMS classification numbers:}   35B35, 35B40, 35D30, 35L10, 35L67.
 

\section{Introduction} Let us consider the maximal monotone operator $ g = \Sgn $ defined on the real line $\R$ by  $\Sgn(s)=\sgn(s)$ for $s\neq 0$ and $\Sgn(0)=[-1,1]$. It has been known for a long time that all solutions $u = u(t)$ of the equation  
\begin{equation}\label{spring}
u'' + \omega^2u + \alpha \Sgn(u_t)\ni 0 \ \text{ in } (0,\infty)\end{equation} where $\alpha, \omega $  are some positive constants stop oscillating in a finite time after which they stabilize at some point of the interval $[- \frac{\alpha}{\omega^2} ,  \frac{\alpha}{\omega^2}] . $ The equation \eqref{spring}  models the motion of a point mass attached to a linear spring damped by a dry friction mechanism. \\

\noindent Given $L>0$, it is natural to ask whether a similar property holds true for the weak solutions of the problem 
\begin{equation}\label{main} u_{tt}-u_{xx}+\Sgn(u_t)\ni 0 \ \text{ in } (0,\infty)\times(0,L)\quad
 u(t,0)=u(t,L)=0,\quad u(0,.)=u_0,\ u_t(0,.)=u_1, \end{equation}
where $(u_0,u_1)\in H^1_0(0,L)\times L^2(0,L), $ representing the oscillation of a linear elastic string damped by a unitary dry friction. The case of an arbitrary friction coefficient can be reduced to unitary friction by a suitable space-time scaling.  It was shown by Brezis in ~\cite{Brezis72} that \eqref{main} generates a contraction semigroup on the energy space $H^1_0(0,L)\times L^2(0,L). $ The \emph{generalized solution} $u$ satisfies
\begin{equation}\label{f}
u_{tt}-u_{xx}=-f \quad\text{in } \mathcal{D}'((0,\infty)\times(0,L)),\qquad f\in L^\infty,\ |f|\le 1,
\end{equation}
where $f$ is a measurable section of $\Sgn(u_t)$. We say that the solution $u$  \emph{stops at time $T$} if $u_t(t, .)=0$ for all $t\ge T$. In~\cite{Haraux78, HarauxThese}, it was established that all weak solutions $(u, u_t)$ of \eqref{main} converge in the energy space $H^1_0(0,L)\times L^2(0,L)$ to an equilibrium solution $ (\phi, 0) $  where $\phi \in (H^2\cap H^1_0) (0, L)$ satisfies $ |\phi _{xx}(x) | \le 1$, a.e. in (0, L) and the question was asked whether any solution stops in a finite time (this problem was raised in the author's thesis \cite{HarauxThese}). Then H.~Cabannes~\cite{Cabannes78} gave the first partial answers, proving stopping in finite time, with explicit stopping time, for triangular initial data and 0 initial velocity, as well as for some data satisfying an inequality with respect to their second derivative (cf. also \cite{Cabannes81} for the detailed proofs). In the sketchy paper \cite{ArX}, the author announced that stopping in finite time implies that both initial slope and  initial velocity are bounded. We shall develop more thoroughly the argument which also gives a lower bound on the stopping time when this regularity restriction is fulfilled. 

\section{Main result}

From now on, for notational convenience we shall sometimes write $h'$ instead of $h_x$ for a function $h$ depending only on $x$. With this convention, we shall prove the following result.  
\begin{theorem}\label{thm:main}
Let $(u_0,u_1)\in H^1_0(0,L)\times L^2(0,L)$ and let $u$ be the generalized solution of~\eqref{main}. If $u$ stops at a finite time T, then  $(u_0',u_1)\in L^\infty\times L^\infty$, and we have \begin{equation}\label{T} T\ge \max \{ ||u_x(0, .)||_{\infty}, ||u_t(0, .)||_{\infty} \}- \frac{L}{2}.\end{equation}\end{theorem}

\begin{corollary}\label{cor:counter}
Let $\tfrac12<p<1$, $u_0(x)=(x(1-x))^p$ with $L=1$, and $u_1=0$. Then $(u_0,u_1)$ has finite energy, $u_0'$ is unbounded near $x=0$ and $x=1$, and the solution does not stop in finite time. Hence finite-time stopping fails for general finite-energy data.
\end{corollary}

\begin{remark}
The question remains open for $(u_0,u_1)\in W^{1,\infty}\times L^\infty$. The theorem says that this class is natural: it is the largest class in which stopping can occur, and it is preserved by the flow.
\end{remark}

\section{On the set of equilibria} The set of equilibria of the semi-group generated by \eqref{main} in the energy space $H^1_0(0,L)\times L^2(0,L) $ is $E\times \{0\}$ where 
$$ E = \{\phi \in H^1_0(0,L), \quad  |\phi _{xx}(x) | \le 1, \quad \rm{ a.e. in } \,\, (0, L)\} $$ 

\begin{proposition} \label{Prop} For any $\phi\in E$, we have 
\begin{equation}\label{phi'}  \forall x \in [0, L] , \quad |\phi _{x}(x) | \le \frac{L}{2} \end{equation} and 
\begin{equation}\label{phi} \forall x \in [0, L] , \quad |\phi (x) | \le \frac{1}{2} x(L-x).\end{equation}\end{proposition} 
\begin{proof}  The inequality \eqref{phi} comes from the general property that the operator ${(-\Delta)}^{-1}$ with Dirichlet boundary conditions is order preserving. In this special one dimensional case there is an easy direct argument as follows: the inequality  $ \phi _{xx}(x)  \ge  -1  $  means that the function  $ d(x) = \phi(x) - \frac{1}{2} x(L-x)$ is convex on $[0, L]$. Hence its graph lies below the chord joining the two end points $(0, 0)$ and $(L, 0)$, i.e.\ below the horizontal axis, which means that $d(x)\le 0$ on $[0, L]$ implying $\phi (x) \le \frac{1}{2} x(L-x)$.   Similarly the inequality  $ \phi _{xx}(x)  \le  1 $  implies $\phi (x) \ge - \frac{1}{2} x(L-x)$. Hence \eqref{phi} is proved. Since the supremum over $[0, L)$ of $\frac{1}{2} x(L-x)$ is equal to $\frac{1}{8} L^2$, extending the function $\phi \in H_0^1(0, L)$ by an odd and 2L-periodic function, we can apply Landau's interpolation inequality and we obtain \eqref{phi'}. \\

\noindent A direct proof of \eqref{phi'} can also be devised as follows: we first estimate the maximum M of $\phi' (= \phi_x) $ on $[0, L]$. By Rolle's theorem, $\phi'$ must vanish somewhere in the interval, hence $M\ge 0$.  Let $ M = \phi'(c)$, a straightforward calculation relying on integration by parts and the boundary conditions provides 
$$ \int_0^c t \phi''(t) dt = cM-\phi(c) ; \quad  \int_c^ L (L-t )\phi''(t) dt = (c-L)M-\phi(c) $$  By subtracting the second equality from the first one we obtain 
$$ LM = \int_0^c t \phi''(t) dt -  \int_c^ L (L-t )\phi''(t) dt  \le \frac {c^2}{2} + \frac {(L-c)^2}{2} $$ Now the identity 
$$ c^2+ (L-c)^2= 2 (c-\frac{L}{2})^2 +  \frac{L^2}{2}$$ implies that 
$$ \max_{c\in [0, L]} \{ c^2+ (L-c)^2\} = L^2 $$ and the conclusion follows easily. 
\end{proof}

\section{Proof of the theorem}

The main basis for Theorem 1 is in fact a special property of one-dimensional wave equations which was introduced in \cite{Haraux09}  for a different purpose. For a simpler and clean approach, we shall rely directly on Riemann's invariants. Let us extend $u$ and $f$ to $x\in\R$ as odd, $2L$-periodic functions, and set $w_\pm=u_t\pm u_x$. For $1\le p<\infty$ we introduce the averaged p-norm  $\Lp{g}=\big(\tfrac1{2L}\int_0^{2L}|g|^p\,dx\big)^{1/p}$. Then we have

\begin{lemma}  For all $s,t\ge0$,
\begin{equation}\label{eq:est}
\Lp{w_\pm(t)}\le \Lp{w_\pm(s)}+|t-s| ,
\end{equation}
with a constant independent of $p$.
\end{lemma}
\begin{proof}
From~\eqref{f}, $(\partial_t-\partial_x)w_+=-f$ and $(\partial_t+\partial_x)w_-=-f$. Thus $w_\pm$ are transported with speed $\mp1$ and perturbed by a source $-f$ with $|f|\le1$. Translations preserve $\Lp{\cdot}$ and the source integrates to at most $|t-s|$ in $\Lp{\cdot}$ , which gives~\eqref{eq:est} in both time directions as a consequence of Duhamel's formula. More precisely, the result follows immediately when $ (u(0), u_t(0)) \in (H^2\cap H^1_0)  \times H^1_0 $  and $f$ is replaced by a suitable regularization bounded with values in  $ H^1_0 $  and uniformly bounded by 1 such as $ (I-\varepsilon \partial_x^2) ^{-1} f $  with $\varepsilon>0 $  tending to $0$. Since for $p<\infty$,  
$(H^2\cap H^1_0)  \times H^1_0 $ is dense in $W^{1,p}_0\times L^p$, the estimate extends by density (letting $\varepsilon$ tend to zero first, then approaching the initial state in $W^{1,p}_0\times L^p$ ) from regular to generalized solutions. \end{proof}

\begin{proof}[Proof of Theorem~\ref{thm:main}]
Assume $(u_x(T),u_t(T))\in L^\infty\times L^\infty$ for some $T\ge 0$, and set $M=\|w_\pm(T)\|_\infty$. Then $\Lp{w_\pm(T)}\le M$ for all $p$. Applying~\eqref{eq:est} with $s=T$ and $t=0$ gives $\Lp{w_\pm(0)}\le M+T$ for all $p<\infty$. A function whose normalized $L^p$ norms are bounded uniformly in $p$ belongs to $L^\infty$, with norm at most that bound. Hence $w_\pm(0)\in L^\infty$, that is $(u_0',u_1)\in L^\infty\times L^\infty$. Now if the string stops at $T$, then $u(t)=u(T)$ for $t\ge T$ since $u_t=0$ on $[T,\infty)$, so $(u(T),0)$ is an equilibrium, i.e.\ $u(T)\in E$. Hence by Proposition~\ref{Prop}, $(u_x(T),u_t(T))=(u_x(T),0)\in L^\infty\times L^\infty$, so we have the first part. In addition, since $u_t(T)= 0$, by Proposition~\ref{Prop}, we have $M=\|w_\pm(T)\|_\infty \le \frac{L}{2}$. From this we deduce 
$$ \|w_\pm(0)\|_\infty \le \frac{L}{2}+T $$ 
Since $ u_t = \frac{1}{2} (w_+ +w_-)$ and $ u_x = \frac{1}{2} (w_+ - w_ -)$ we find $$ \max \{||u_t(0)||_{\infty}, ||u_x(0)||_{\infty}   \} \le \frac{L}{2}+T $$ which is equivalent to \eqref{T}
\end{proof}

\begin{proof}[Proof of Corollary~\ref{cor:counter}]
$u_0'(x)=p\,(x(1-x))^{p-1}(1-2x)$, which is in $L^2$ iff $2(p-1)>-1$, i.e.\ $p>\tfrac12$, and is unbounded near $0$ and $1$ iff $p<1$. Apply Theorem~\ref{thm:main}.
\end{proof}

\section{Some remarks} It is natural to ask about optimality of the condition \eqref{T}. 

\begin{remark} The work of Henri Cabannes \cite{Cabannes78, Cabannes81},  shows that in some important cases  this condition cannot be strengthened. In particular when 
$$ u_0(x) = (m+\frac{1}{2} )x(L-x); \quad u_1(x)\equiv 0$$ for some nonnegative integer $ m$, we have $\max \{ ||u_x(0, .)||_{\infty}, ||u_t(0, .)||_{\infty} \}- \frac{L}{2} = m L$, which is exactly equal to the stopping time computed in \cite{Cabannes78, Cabannes81}. On the other hand, for the symmetric tent $ u_0(x) = k\inf \{x, L-x\} $ and zero initial velocity, it is not difficult to check, relying again on \cite{Cabannes78, Cabannes81}, that the actual stopping time is generally larger than twice the lower bound \eqref{T}. \end{remark}

\begin{remark}
The argument for the proof of Theorem 1  uses only the linear structure with a bounded right-hand side and holds in one space dimension. The time reversal is legitimate because the estimate~\eqref{eq:est} does not depend on the sign of the friction. For the membrane, regularity is not preserved in this way. But anyway, dry friction does not make sense physically for dimensions greater than 1. 
\end{remark}

\begin{remark}
If $(u_0',u_1)\in L^\infty\times L^\infty ,$ as a consequence of  \cite {Haraux09}, Corollaries 2.2--2.3,  we know that actually $ (u_x(t),u_t(t))$ remains bounded  uniformly for $t\ge 0$  with values in $L^\infty\times L^\infty $, this is immediate if the operator $g= \Sgn $  is replaced by its Yosida regularization  $g_\lambda$ and the result follows by letting $\lambda$ tend to $0$. But this property is only a starting point which does not allow us to conclude to finite stopping.

\end{remark}

\end{document}